\documentclass[11pt,a4paper,reqno]{amsart}
\usepackage[T1]{fontenc}
\usepackage{lmodern,amsmath,amssymb,amsthm,mathtools,booktabs}
\usepackage[margin=28mm,headheight=15pt]{geometry}
\usepackage[colorlinks=true,linkcolor=blue,citecolor=blue,urlcolor=blue]{hyperref}
\usepackage{microtype}

\newif\ifreviewcopy
\reviewcopyfalse
\ifreviewcopy\usepackage{lineno}\AtBeginDocument{\linenumbers}\fi
\allowdisplaybreaks
\newtheorem{theorem}{Theorem}[section]
\newtheorem{proposition}[theorem]{Proposition}
\newtheorem{lemma}[theorem]{Lemma}
\newtheorem{corollary}[theorem]{Corollary}
\newtheorem{remark}[theorem]{Remark}
\numberwithin{equation}{section}
\newcommand{\C}{\mathbb C}
\newcommand{\R}{\mathbb R}
\newcommand{\PP}{\mathbb P}
\newcommand{\g}{\mathfrak g}
\newcommand{\so}{\mathfrak{so}}
\newcommand{\OO}{\mathcal O}
\newcommand{\Hilb}{\operatorname{Hilb}}
\newcommand{\Spec}{\operatorname{Spec}}
\newcommand{\Proj}{\operatorname{Proj}}
\newcommand{\Res}{\operatorname{Res}}
\title[Minimal nilpotent cones in orthogonal block subalgebras]
{Minimal Nilpotent Cones in\\
Orthogonal Block Subalgebras:\\
Scheme Structure and a Reducedness Criterion}

\author[X. Fan]{Xingya Fan}
\address[X. Fan]{College of Mathematics and System Sciences, Xinjiang University,
Urumqi 830017, China}
\email{fanxingya@xju.edu.cn}

\author[C. Lan]{Chao Lan}
\address[C. Lan]{College of Mathematics and System Sciences, Xinjiang University,
Urumqi 830017, China}
\email{lanchao1027@163.com}

\author[Y. Luan]{Yongzhi Luan}
\address[Y. Luan]{School of Mathematics, Shandong University, Jinan 250100, China}
\email{luanyongzhi@email.sdu.edu.cn}

\date{\today}

\hypersetup{pdftitle={Minimal Nilpotent Cones in Orthogonal Block Subalgebras:
Scheme Structure and a Reducedness Criterion},
pdfauthor={Xingya Fan, Chao Lan, Yongzhi Luan}}

\begin{document}
\begin{abstract}
Let $V=\bigoplus_{i=1}^r V_i$ be an orthogonal direct sum of
nondegenerate complex quadratic spaces, with $\dim V\geq5$.
We determine the scheme-theoretic intersection $S$ of the minimal
nilpotent cone in $\so(V)$ with $\bigoplus_i\so(V_i)$.
Its coordinate ring is a fiber product of graded algebras, one for
each block. The intersection is reduced if and only if no block has
dimension two or three. A block of dimension two contributes one
linear form to the nilradical, and a block of dimension three
contributes three. The maximal ideal of the origin annihilates all
these forms. For two equal blocks of size $n\geq5$, we compare $S$ with the
complexification of the real Zariski closure of the minimal nonzero
nilpotent orbit in a symmetric subalgebra of $\so^*(2n)$. This complexification is a product of
two minimal nilpotent cones, and $S$ is its reduced singular locus.
When all blocks have size at least four, we describe the Jacobian
minors of the product of the individual irreducible cones. This
gives a criterion for a single tangent space dimension bound to
recover $S$ after reduction. We relate the resulting ideals to
ideals of Veronese type.
\end{abstract}

\maketitle

\section{Introduction}

For $n\geq1$, write $\mathfrak s_n=\so(n,\C)$. For $n\geq5$,
let $Y_n$ denote the reduced Zariski closure of the unique minimal
nonzero nilpotent orbit in $\mathfrak s_n$. Let
$V=\bigoplus_{i=1}^r V_i$ be an orthogonal direct sum of
nondegenerate complex quadratic spaces, with $n_i=\dim V_i\geq1$
and $N=\sum_i n_i\geq5$. We consider the scheme-theoretic intersection
\[
    S:=Y_N\cap\mathfrak h,\quad
    \mathfrak h:=\bigoplus_{i=1}^r\so(V_i)\subseteq\so(V),
\]
where we have identified $\so(V)$ with $\mathfrak s_N$ by choosing
an orthonormal basis in each $V_i$.

Consider first the decomposition $8=3+5$. Put
\[
   S_{3,5}=Y_8\cap(\mathfrak s_3\oplus\mathfrak s_5).
\]
A nonzero element of $S_{3,5}$ has rank two and square zero.
Since a skew-symmetric matrix has even rank, only one of the two
blocks can be nonzero. Its image is a totally isotropic two-plane.
There is no such plane in $\C^3$. Thus $(S_{3,5})_{\rm red}=\{0\}\times Y_5$.
On the other hand, the defining ideal of $Y_8$ contains no linear
forms. What becomes of the three coordinates of $\mathfrak s_3$
on restriction to $S_{3,5}$? We shall see that they are linearly
independent in $\C[S_{3,5}]$ and that their products with all
linear forms vanish. In particular,
\[
   \Hilb_{\C[S_{3,5}]}(z)=\Hilb_{\C[Y_5]}(z)+3z.
\]

For two blocks, $\mathfrak h$ is the fixed subalgebra of an
involution. Panyushev classified the symmetric pairs for which
the minimal nonzero nilpotent orbit misses the fixed subalgebra
\cite[Theorem~4.3, p.~607]{Panyushev}. His description of the
quotient by the negative of the involution also determines the
intersections for $(2,3)$ and $(3,3)$, as we explain in
Section~\ref{sec:lowblocks}. For projections of more general
nilpotent orbits to reductive subalgebras, see
\cite[Section~1, pp.~423--425]{PanyushevShared}.

When all the blocks have dimension two, $\mathfrak h$ is a Cartan
subalgebra of $\so(2r,\C)$. Shlykov proved in types $A$, $D$ and $E$
that the restriction of the ideal of the minimal cone to a Cartan
subalgebra is the square of the maximal ideal at the origin
\cite[Theorem~2.2, p.~1812]{Shlykov}. In type $A$, Jia and Li
proved that the intersection with the subspace of matrices having
zero diagonal is reduced and Gorenstein
\cite[Theorem~6.3, p.~12]{JiaLi}.

We shall allow arbitrary block sizes. In an orthonormal basis the
ideal of $Y_N$ is generated by the entries of the matrix square
and the four-index Pfaffians
\cite[Theorems~2.1 and~2.9, pp.~281, 289]{EMM}.
On a block diagonal matrix, squaring gives equations within each
block. The Pfaffian on two indices from each of two blocks is the
product, up to sign, of the corresponding coordinates. These two
observations separate the calculation of $\C[S]$ into a calculation
for a single block and a rule for multiplying different blocks.

For $n\geq5$, put $R_n=\C[Y_n]$ and $H_n(z)=\Hilb_{R_n}(z)$.
We denote the coordinate ring of the $\mathfrak{sl}_2$ nilpotent cone by
$Q=\C[u,v,w]/(uv-w^2)$, where $u,v,w$ have degree one.
We take fiber products over the ground field by evaluation at the origin.
Let $T=(x_{ab})$ be the generic skew-symmetric matrix of size $n$.
We write
\[
    p_{abcd}=x_{ab}x_{cd}-x_{ac}x_{bd}+x_{ad}x_{bc}\quad(a<b<c<d),
    \quad
    q_{ab}=(T^2)_{ab}\quad(a\leq b).
\]
Denote by $J_n$ the ideal of $\C[\mathfrak s_n]$ generated by
these quadrics and put $D_n=\C[\mathfrak s_n]/J_n$. In particular,
$D_n$ is defined also for $n<5$.

Write $A=\C[\mathfrak h]$ and let $L_i$ be the ideal of $A$ generated
by the coordinates of the $i$th block. We use $J_{n_i}A$ for the
extension of $J_{n_i}$ from that block. Since restriction
$\operatorname{res}_{\mathfrak h}:\C[\mathfrak s_N]\to A$ is
surjective, the ideal of $S$ in $A$ is
\[
   \mathcal I_S=\operatorname{res}_{\mathfrak h} I(Y_N)
              =(I(Y_N)+I(\mathfrak h))/I(\mathfrak h).
\]

\begin{theorem}\label{thm:allblocks}
Let $V=\bigoplus_{i=1}^r V_i$, $\mathfrak h$ and $S$ be as above,
where $r\geq1$, $n_i=\dim V_i\geq1$ and $\sum_i n_i=N\geq5$.
\begin{enumerate}
\item[\rm(A1)] The restricted defining ideal is
\[
    \mathcal I_S=\sum_{i=1}^r J_{n_i}A+\sum_{i<j}L_iL_j .
\]

\item[\rm(A2)] We have an isomorphism of graded algebras
\[
    \C[S]\simeq D_{n_1}\times_\C\cdots\times_\C D_{n_r},
\]
where
\[
    D_n\simeq
    \begin{cases}
        \C,&n=1,\\
        \C[t]/(t^2),&n=2,\\
        \C[a,b,c]/(a,b,c)^2,&n=3,\\
        Q\times_\C Q,&n=4,\\
        R_n,&n\geq5,
    \end{cases}
\]
in the standard grading. For $n=4$, the two copies of $Q$
correspond to the two simple ideals of $\mathfrak s_4$.
\end{enumerate}
\end{theorem}

\goodbreak
\begin{theorem}\label{thm:nilradical}
In the notation of Theorem~\ref{thm:allblocks}, let $B=\C[S]$,
$b_j=\#\{i:n_i=j\}$ and $B_{>0}=\bigoplus_{k>0}B_k$.
\begin{enumerate}
\item[\rm(B1)] The nilradical of $B$ is
\[
    E=\bigoplus_{\{i:\,n_i\in\{2,3\}\}}E_i ,
\]
where $E_i$ is the positive-degree part of the $i$th block factor. It
is concentrated in degree one and satisfies
\[
    \dim_\C E=b_2+3b_3,\quad E^2=0,\quad B_{>0}E=0 .
\]
The reduction map $B\to B_{\mathrm{red}}$ admits a graded algebra
section. Thus $B$ is a split square-zero extension of
$B_{\mathrm{red}}$ by $E$, with underlying graded vector space
$B_{\mathrm{red}}\oplus E$ and multiplication
\[
    (b,e)(b',e')=(bb',\,b(0)e'+b'(0)e).
\]
\item[\rm(B2)] $S$ is reduced if and only if $b_2=b_3=0$.
\item[\rm(B3)] The reduction $S_{\rm red}$ is the union of the origin,
one cone $Y_{n_i}$ for each $n_i\geq5$, and two $\mathfrak{sl}_2$
nilpotent cones for each $n_i=4$. These cones lie in distinct simple
ideals of $\mathfrak h$ and meet pairwise at the origin.
If every $n_i\leq3$, then $S_{\rm red}=\{0\}$ and
\[
    \operatorname{length}\C[S]=1+b_2+3b_3 .
\]
If $E\neq0$, then the annihilator of $E$ is $B_{>0}$, the
scheme-theoretic support of $E$ is the reduced origin, and
$\mathcal O_{S,0}$ has depth zero.
\end{enumerate}
\end{theorem}

Since the factors in Theorem~\ref{thm:allblocks} have a common
constant term, we get
\begin{equation}\label{eq:allhilbert}
 \Hilb_B(z)=1+(b_2+3b_3)z+2b_4\bigl(h(z)-1\bigr)
      +\sum_{n_i\geq5}\bigl(H_{n_i}(z)-1\bigr),
 \qquad h(z)=\frac{1+z}{(1-z)^2}.
\end{equation}
Here $h(z)=\Hilb_Q(z)$. In particular, a one-dimensional block
makes no contribution in positive degree.

The case of two equal blocks admits a natural interpretation
in terms of real nilpotent orbits. For $n\geq5$, consider the
symmetric subalgebra
\begin{equation}\label{eq:block}
\g_+(2n)=\left\{X(A_0,B_0)=\begin{pmatrix}A_0&iB_0\\iB_0&A_0\end{pmatrix}
: A_0,B_0\in M_n(\R)\ \text{skew-symmetric}\right\}
\subset\so^*(2n).
\end{equation}
In Section~\ref{sec:matrix} we show that $X(A_0,B_0)\mapsto A_0+iB_0$
identifies $\g_+(2n)$ with $\mathfrak s_n$ viewed as a real Lie algebra.
On complexifying, we obtain two independent blocks $u,v\in\mathfrak s_n$.
Conjugation with respect to the real form interchanges the blocks
and conjugates their entries, i.e., $\sigma(u,v)=(\bar v,\bar u)$.
By Theorem~\ref{thm:allblocks}, we have
\[
    U_n:=Y_{2n}\cap(\g_+(2n)\otimes_\R\C)
    =(Y_n\times\{0\})\cup(\{0\}\times Y_n)
\]
with its reduced scheme structure.

We can also start with the minimal nonzero real nilpotent orbit
of $\g_+(2n)$. Denote its real Zariski closure by $Z_n$.
The orbit of such a point under the complex adjoint group of
$\g_+(2n)\otimes_\R\C$ is the product of two minimal complex orbits
\cite[Section~2, p.~251, and proof of Theorem~3.4, p.~255]{Okuda}.
By restriction of scalars we obtain $(Z_n)_\C=Y_n\times Y_n$
as schemes (Lemma~\ref{lem:restriction}).
In particular, the two coordinate rings are
\[
     \C[U_n]\simeq R_n\times_\C R_n,\qquad
     \C[(Z_n)_\C]\simeq R_n\otimes_\C R_n.
\]
We show in Proposition~\ref{prop:comparison} that
$U_n=\operatorname{Sing}((Z_n)_\C)_{\mathrm{red}}$.

Now suppose that there are at least three blocks, all of size at
least five. The singular locus of the product of their cones contains
points with two nonzero components. Can one still recover
$S$ by imposing a lower bound on the dimension of the tangent space?
Order the blocks so that $n_1\leq\cdots\leq n_r$ and put
$\gamma_i=\binom{n_i}{2}-(2n_i-6)$. We prove that such a bound
exists precisely when $\gamma_r<\gamma_1+\gamma_2$.
Theorem~\ref{thm:fitting} also treats blocks of size four, each of
which gives two simple factors. The calculation rests on a property
of a single cone. In its coordinate ring, the minors of a given size
span the entire graded piece of that degree whenever one of the
minors is nonzero. Once we pass to a product, the possible
multidegrees are those of the generators of an ideal of Veronese
type. In Corollary~\ref{cor:socle} we use the known monomial
socle calculation to describe the corresponding representations
on the cones.

Throughout the paper, orbit closures carry their reduced structures,
intersections are scheme-theoretic unless otherwise stated, and all
gradings are induced by linear coordinates. Orbits are taken under
connected inner automorphism groups, and real orbit closures are
taken in the real Zariski topology. For a real algebra $A$, we identify
the real points of $\Spec A$ with the complex points of
$\Spec(A\otimes_\R\C)$ fixed by conjugation relative to $A$.
We write $X(\C)^\sigma$ for the fixed points of a real structure
$\sigma$ on $X$, and $\operatorname{Sing}(X)_{\rm red}$ for the
reduced singular locus.

In Section~\ref{sec:orthogonal} we calculate the restricted ideal
and give the matrix realization of $\g_+(2n)$. Sections~\ref{sec:hilbert}
and~\ref{sec:restriction} deal with the Hilbert series and the real
orbit closure, respectively. We compare the two constructions in
Section~\ref{sec:comparison} and compute the Fitting ideals in
Section~\ref{sec:fitting}.

\section{Scheme-theoretic block intersections}\label{sec:orthogonal}
\subsection{The ambient minimal nilpotent cone}\label{sec:cone}

Let $n\geq 5$ and let $V=\C^n$ be equipped
with the standard symmetric bilinear form
$\langle x,y\rangle=x^t y$.
We identify the orthogonal Lie algebra
$\so(V)$ with
\[
    \mathfrak{s}_n
    =\so(n,\C)
    =\{T\in M_n(\C):T^t=-T\}.
\]
Let $\mathcal O_{\min}$ denote its unique minimal
nonzero nilpotent orbit and let
$Y_n=\overline{\mathcal O_{\min}}$ be its reduced
Zariski closure.

The standard $\operatorname{SO}(V)$-equivariant
isomorphism
\[
    \Psi:\bigwedge^2V\xrightarrow{\sim}\so(V),
    \quad u\wedge v\longmapsto T_{u,v},
\]
is defined by
\[
    T_{u,v}(x)
    =\langle u,x\rangle v-\langle v,x\rangle u,
    \quad x\in V.
\]
In matrix form, $T_{u,v}=vu^t-uv^t$.

If $u,v$ are linearly independent and
$W=\operatorname{span}\{u,v\}$, then
\[
    \operatorname{im}T_{u,v}=W,
    \quad \ker T_{u,v}=W^\perp.
\]
Thus $\operatorname{rank}T_{u,v}=2$, and
$T_{u,v}^2=0$ if and only if $W$ is totally
isotropic.
Conversely, if $T\in\so(V)$ has rank two
and satisfies $T^2=0$, then
$ \langle Tx,Ty\rangle=-\langle x,T^2y\rangle=0,$
so $W=\operatorname{im}T$ is totally isotropic.
Since $\ker T=W^\perp$, the induced skew-symmetric
map $V/W^\perp\simeq W^*\to W$ corresponds to a
nonzero bivector in $\bigwedge^2W$.

For $n\geq 5$, the group $\operatorname{SO}(V)$
acts transitively on totally isotropic two-planes,
and the stabilizer of $W$ acts on $\bigwedge^2W$
through the surjective determinant character of
$\operatorname{GL}(W)$.
Hence the set
\[
    \mathcal O
    =\{T\in\so(V):
        T^2=0,\ \operatorname{rank}T=2\}
\]
is a single nonzero nilpotent orbit.
Since skew-symmetric matrices have even rank, the
nonzero points of the closed set
$\{T\in\so(V):T^2=0,\ \operatorname{rank}T\leq2\}$
are exactly the points of $\mathcal O$. Moreover,
$\mathcal O$ is invariant under nonzero scalar
multiplication, so for each $T\in\mathcal O$ the punctured line
$\C^\times T$ lies in $\mathcal O$ and its closure contains $0$. Thus
$\overline{\mathcal O}=\mathcal O\sqcup\{0\}$.
Therefore $\mathcal O=\mathcal O_{\min}$, and
set-theoretically,
\[
    Y_n(\C)
    =\{T\in\so(V):
        T^2=0,\ \operatorname{rank}T\leq 2\}.
\]

The Jordan type of an element of $\mathcal O_{\min}$ is
$(2^2,1^{n-4})$. Since $n\geq5$, this partition has a part of
size one. In particular it is not very even, and it determines
a single orbit also in type $D$
\cite[Theorems~5.1.2 and~5.1.4, p.~70]{CM}.
Under the identification induced by $\Psi$,
we obtain
\begin{equation}
    G_n:=\PP(Y_n)
    =\operatorname{OGr}(2,n)
    \subset\PP\left(\bigwedge^2V\right),
    \label{eq:OGr}
\end{equation}
where $\operatorname{OGr}(2,n)$ is the Grassmannian
of totally isotropic two-planes in its
Pl\"ucker embedding.

By Wang's formula \cite[Theorem~1, p.~935]{Wang},
$\dim_{\C}\mathcal O_{\min}=2h^\vee-2$,
where $h^\vee=n-2$ is the dual Coxeter number
of $\mathfrak{s}_n$. Thus
\[
    \dim_{\C}Y_n=2n-6,
    \quad
    \dim_{\C}G_n=2n-7.
\]

\subsection{General orthogonal block intersections}\label{sec:blocks}
For a nondegenerate quadratic space $W$ of dimension at least five,
write $Y(W)$ for the minimal nilpotent cone in $\so(W)$.
Section~\ref{sec:cone} gives
\begin{equation}\label{eq:rankcone}
 Y(W)(\C)=\{T\in\so(W):T^2=0,\ \operatorname{rank}T\leq2\}.
\end{equation}
We now need the ideal of this cone.

Let $N\geq5$ and put $I_N=I(Y_N)$. Denote by $\theta$ the highest
root of $\mathfrak s_N$ and by $V(\lambda)$ the irreducible module
of highest weight $\lambda$.
Let $G=\operatorname{SO}_N(\C)$ and choose a highest-weight vector
$v_\theta$ in the adjoint representation. Under \eqref{eq:OGr},
the line $\C v_\theta$ represents a totally isotropic two-plane.
Thus $Y_N=\overline{Gv_\theta}$. The restriction map
$\C[\mathfrak s_N]_k\to\C[Y_N]_k$ is surjective, with kernel
$(I_N)_k$. Its dual therefore embeds $(R_N)_k^*$ into
$\operatorname{Sym}^k(\mathfrak s_N)$. The image is the span of the
evaluation vectors $(g v_\theta)^k$ for $g\in G$, which is the Cartan
component $V(k\theta)$ generated by $v_\theta^k$. Consequently,
\begin{equation}\label{eq:cartan}
(R_N)_k\simeq V(k\theta)^*,\quad k\geq0.
\end{equation}
By Kostant's quadratic generation theorem
\cite[Theorem~4.44 and Section~4.3.6.1, pp.~150--151]{Wallach},
$I_N$ is generated by $(I_N)_2$.

\begin{lemma}\label{lem:quadrics}
Let $N\geq 5$, and let $T=(x_{ab})$ be the generic
skew-symmetric matrix of size $N$ in an orthonormal basis, with
$x_{ba}=-x_{ab}$ and $x_{aa}=0$. Then the defining ideal $I_N$ of the
minimal nilpotent cone $Y_N$ is
\[
I_N=J_N:=(p_{abcd}:a<b<c<d)+(q_{ab}:a\leq b),
\]
where
\[
p_{abcd}
=x_{ab}x_{cd}-x_{ac}x_{bd}+x_{ad}x_{bc},
\quad
q_{ab}=(T^2)_{ab}=\sum_{c=1}^N x_{ac}x_{cb}.
\]
\end{lemma}

\begin{proof}
By \eqref{eq:rankcone}, $J_N\subseteq I_N$. We first show that the
quadrics listed above are linearly independent. Each monomial of
$p_{abcd}$ involves four distinct indices, which determine the
Pfaffian. For $a<b$, a monomial of $q_{ab}$ involves three indices,
and the two indices occurring just once are $a$ and $b$. It remains
to consider
\[
     q_{aa}=-\sum_{c\ne a}x_{ac}^2 .
\]
If $\sum_a t_aq_{aa}=0$, then comparison of the coefficients of
$x_{ab}^2$ gives $t_a+t_b=0$ for every $a<b$. Taking any three
indices, we get $t_a=0$ for all $a$.

By \eqref{eq:cartan} and the Weyl dimension formula
(see Appendix~\ref{app:verification} with $k=2$), we have
\[
    \dim(R_N)_2=\dim V(2\theta)=\frac{N(N+1)(N+2)(N-3)}{12}.
\]
Putting $d=\binom N2$, we obtain
\[
    \dim(I_N)_2=\binom{d+1}{2}-\dim V(2\theta)
    =\binom N4+\frac{N(N+1)}2=\dim(J_N)_2.
\]
Hence $(I_N)_2=(J_N)_2$, which proves the lemma.
\end{proof}

\begin{remark}\label{rem:EMM}
Lemma~\ref{lem:quadrics} is the case $k=2$, $N>2k$, of
\cite[Theorems~2.1 and~2.9, pp.~281, 289]{EMM}. The strict
inequality is important here. We calculate $J_4$ separately.
\end{remark}

\begin{lemma}\label{lem:lowfactors}
The algebras $D_n$ for $1\leq n\leq4$ are those listed in
Theorem~\ref{thm:allblocks}.
\end{lemma}
\begin{proof}
There are no coordinates when $n=1$. For $n=2$, the generic skew-symmetric matrix has square $-t^2 I_2$, so $J_2=(t^2)$.
For $n=3$ the generic block and its square are
\[
T=\begin{pmatrix}0&a&b\\-a&0&c\\-b&-c&0\end{pmatrix},\quad
T^2=\begin{pmatrix}
-a^2-b^2&-bc&ac\\
-bc&-a^2-c^2&-ab\\
ac&-ab&-b^2-c^2
\end{pmatrix}.
\]
The diagonal entries span the three squares, and the off-diagonal
entries span the three mixed monomials. There are no four-index
Pfaffians, so $J_3=(a,b,c)^2$.

For $n=4$, choose two-dimensional symplectic spaces $U,W$.
The product of the two alternating forms defines a nondegenerate
symmetric bilinear form on $U\otimes W$. Consider the homomorphism
\[
 \mathfrak{sl}(U)\oplus\mathfrak{sl}(W)\longrightarrow\so(U\otimes W),
 \qquad (X,Y)\longmapsto T=X\otimes1+1\otimes Y.
\]
Since $\mathfrak{sl}(U)=\mathfrak{sp}(U)$ and similarly for $W$,
we have $\langle T\xi,\eta\rangle+\langle\xi,T\eta\rangle=0$.
The two partial traces of $T$ are $2X$ and $2Y$. Thus the map is
injective, and both Lie algebras have dimension six. By the
Cayley--Hamilton theorem,
\[
(X\otimes1+1\otimes Y)^2
=-(\det X+\det Y)\,1\otimes1+2X\otimes Y.
\]
Choose coordinates $x_1,x_2,x_3$ on $\mathfrak{sl}(U)$ and
$y_1,y_2,y_3$ on $\mathfrak{sl}(W)$. Taking the trace of $T^2$
gives $-4(\det X+\det Y)$. Subtracting the scalar part of $T^2$,
we are left with $2X\otimes Y$, whose coordinates span all the
$x_\alpha y_\beta$. Hence the entries of $T^2$ generate the ideal
\[
    (\det X+\det Y,\ x_\alpha y_\beta:1\leq\alpha,\beta\leq3).
\]

There is one more equation, namely the Pfaffian of $T$ in an
orthonormal basis. If the eigenvalues of $X$ and $Y$ are
$\pm a$ and $\pm b$, respectively, triangularizing the two matrices
gives
\[
    \det T=(a+b)(a-b)(-a+b)(-a-b)
          =(a^2-b^2)^2=(\det X-\det Y)^2.
\]
Since $\operatorname{Pf}(T)^2=\det T$ and the polynomial ring is
a domain, $\operatorname{Pf}(T)=\pm(\det X-\det Y)$. Combining
the sum and the difference, we obtain
\[
     J_4=(\det X,\det Y,\ x_\alpha y_\beta:1\leq\alpha,\beta\leq3).
\]
Each determinant is a nondegenerate ternary quadratic form.
Restriction to the two summands therefore induces a map
$D_4\to Q\times_\C Q$. It is surjective, since classes represented
by $f(x)$ and $g(y)$ with common constant term $c$ lift to
$f(x)+g(y)-c$. It is injective, since modulo the mixed products
we have $h(x,y)=h(x,0)+h(0,y)-h(0,0)$, and a class in the kernel
has both restrictions zero modulo the corresponding determinants.
\end{proof}

\begin{proof}[Proof of Theorem~\ref{thm:allblocks}]
Choose an orthonormal basis of each $V_i$. In the resulting basis
of $V$, the restriction of $T$ to $\mathfrak h$ is
$\operatorname{diag}(T_1,\ldots,T_r)$.

\smallskip
\noindent\textup{(A1)}
By Lemma~\ref{lem:quadrics}, the defining ideal $I(Y_N)$ is generated
by the entries of $T^2$ and the four-index Pfaffians.
Since
\[
    T^2=\operatorname{diag}(T_1^2,\ldots,T_r^2),
\]
we see that the entries of $T^2$ restrict to the entries of the
$T_i^2$ on the diagonal blocks and to zero elsewhere.
A four-index Pfaffian restricts to an internal Pfaffian when all four
indices lie in the same block, to a product
\[
    \pm x_{ab}^{(i)}x_{cd}^{(j)}
\]
when two indices lie in each of two distinct blocks, and to zero
otherwise. Conversely, every such mixed product comes from a Pfaffian
with those four indices.
Hence we obtain
\begin{equation}
    \mathcal I_S
    =\operatorname{res}_{\mathfrak h}(I(Y_N))
    =\sum_{i=1}^r J_{n_i}A
      +\sum_{i<j}L_iL_j
    =:K.
    \label{eq:block-restricted-ideal}
\end{equation}
This is an equality of ideals in $A$, without taking radicals, and it
holds for all $n_i\geq1$.

\smallskip
\noindent\textup{(A2)}
Set $D_{n_i}=\C[\mathfrak s_{n_i}]/J_{n_i}$ and
$\mathfrak d_i=(D_{n_i})_{>0}$.
Quotienting first by the internal ideals, we get
\[
    A\bigg/\sum_{i=1}^r J_{n_i}A
    \simeq
    \bigotimes_{i=1}^r D_{n_i},
\]
where each block algebra decomposes as
$D_{n_i}=\C\oplus\mathfrak d_i$.
The images of the linear coordinates of the $i$th block generate
$\mathfrak d_i$ as an ideal. Thus the image of $\sum_{i<j}L_iL_j$
is the direct sum of the tensor summands in which at least two
factors have positive degree. It follows that
\begin{equation}
    B=\C[S]=A/K
    \simeq
    \C\oplus
    \bigoplus_{i=1}^r\mathfrak d_i,
    \qquad
    \mathfrak d_i\mathfrak d_j=0
    \quad(i\neq j).
    \label{eq:block-graded-decomposition}
\end{equation}
Here, the multiplication on each $\mathfrak d_i$ is inherited from
$D_{n_i}$.

The map
\[
  c+\sum_{i=1}^r f_i\longmapsto (c+f_1,\ldots,c+f_r),
  \qquad c\in\C,\quad f_i\in\mathfrak d_i,
\]
preserves products by \eqref{eq:block-graded-decomposition}.
Since every tuple in the fiber product has a unique expression of
this form, we obtain the required graded algebra isomorphism.
Finally, by Lemmas~\ref{lem:quadrics} and~\ref{lem:lowfactors}, we
identify every block factor $D_{n_i}$ as claimed.
\end{proof}

\begin{proof}[Proof of Theorem~\ref{thm:nilradical}]
We use the decomposition \eqref{eq:block-graded-decomposition}
with $\mathfrak d_i=(D_{n_i})_{>0}$.

\smallskip
\noindent\textup{(B1)}
The block algebras $D_n$ are reduced for $n=1$
and $n\geq4$, while for $n=2,3$ their nilradicals
are precisely their positive-degree parts.
Since $B$ is a subalgebra of the finite direct
product $\prod_i D_{n_i}$, we obtain
\[
    E=\operatorname{Nil}(B)
    =\bigoplus_{\{i:n_i\in\{2,3\}\}}\mathfrak d_i.
\]
Thus $E$ is concentrated in degree one and satisfies
\[
    \dim_{\C}E=b_2+3b_3,\qquad
    E^2=0,\qquad B_{>0}E=0.
\]

The graded subalgebra
\[
    C=\C\oplus
    \bigoplus_{\{i:n_i\notin\{2,3\}\}}\mathfrak d_i
    \subseteq B
\]
maps isomorphically onto $B_{\mathrm{red}}=B/E$,
and hence gives a graded algebra section of the
reduction map. Since $B_{>0}E=0$, the resulting
split square-zero extension has multiplication
\[
    (b,e)(b',e')
    =(bb',\,b(0)e'+b'(0)e).
\]

\smallskip
\noindent\textup{(B2)}
By \textup{(B1)}, $B$ is reduced if and only if
$E=0$, or equivalently, $b_2=b_3=0$.

\smallskip
\noindent\textup{(B3)}
Theorem~\ref{thm:allblocks} and \textup{(B1)} give
\[
    B_{\mathrm{red}}\simeq
    (D_{n_1})_{\mathrm{red}}\times_{\C}
    \cdots\times_{\C}(D_{n_r})_{\mathrm{red}}.
\]
Here, the factors with $n_i\leq3$ contribute only the origin, those
with $n_i\geq5$ contribute the cones $Y_{n_i}$, and each
four-dimensional block contributes the two nilpotent cones in its two
simple ideals. Thus we get the asserted reduced union.
These positive-dimensional cones lie in pairwise distinct simple ideals
of $\mathfrak h$, so they meet pairwise scheme-theoretically at the
reduced origin.
If all $n_i\leq3$, then $B_{\mathrm{red}}=\C$ and $B=\C\oplus E$ is
a finite-dimensional local Artinian algebra, so we have
\[
    \operatorname{length}B
    =\dim_{\C}B
    =1+b_2+3b_3.
\]

Finally, suppose that $E\neq0$. Since every element
$b\in B$ acts on $E$ by the scalar $b(0)$, we have
\[
    \operatorname{Ann}_B(E)=B_{>0}.
\]
Thus the scheme-theoretic support of $E$ is the
reduced origin. Moreover, putting $\mathfrak m=B_{>0}$,
we have $E_{\mathfrak m}\neq0$ and
$\mathfrak m B_{\mathfrak m}E_{\mathfrak m}=0$.
Hence
$
    \operatorname{depth}\mathcal O_{S,0}=0.
$
\end{proof}

\goodbreak
\begin{corollary}\label{thm:blocks}
Suppose that $r\geq2$ and $n_i\geq5$ for every $i$. Denote the
block inclusions by $\iota_i:\so(V_i)\hookrightarrow\mathfrak h$.
\begin{enumerate}
\item[\rm(i)] The intersection $S=Y(V)\cap\mathfrak h$ is reduced and
\[
S=\bigcup_i\iota_i(Y(V_i)),\quad
\C[S]\simeq\{(f_i)\in\prod_i\C[Y(V_i)]:f_1(0)=\cdots=f_r(0)\}.
\]
Consequently $I(Y(V))+I(\mathfrak h)$ is radical in $\C[\so(V)]$ and
$\Hilb_{\C[S]}(z)=\sum_iH_{n_i}(z)-(r-1)$.
\item[\rm(ii)] The reduced singular locus is $\{0\}$, the tangent space is
$T_0S=\mathfrak h$, and the tangent cone at the origin is
$C_0S\simeq S$. The local ring $\mathcal O_{S,0}$ has depth one
and is neither normal, Cohen--Macaulay, nor Gorenstein.
\item[\rm(iii)] If a conjugate-linear involutive Lie automorphism $\sigma$
of $\mathfrak h$ permutes the blocks without a fixed block, then
$S(\C)^\sigma=\{0\}$.
\end{enumerate}
\end{corollary}

\begin{proof}
By Theorem~\ref{thm:allblocks}, $B=\C[S]$ is the subalgebra of
$\prod_i\C[Y(V_i)]$ consisting of tuples with a common constant
term. Each factor is a domain. This proves the reducedness and the
description of the union in \textup{(i)}. The Hilbert series follows
from \eqref{eq:allhilbert}.

Off the origin, $S$ is a disjoint union of smooth orbits.
At the origin the equations have no linear terms, so
\[
    T_0S=\mathfrak h,\qquad
    \dim T_0S=\sum_i\binom{n_i}{2}>\max_i(2n_i-6)=\dim_0 S .
\]
Thus the origin is singular. Put $\mathfrak m=B_{>0}$.
Since $B$ is generated in degree one,
$\mathfrak m^k/\mathfrak m^{k+1}=B_k$ under the natural
identification. Localization at $\mathfrak m$ leaves these quotients
unchanged, so the tangent cone is $S$.

For the depth assertion, put $A_i=\mathcal O_{Y(V_i),0}$.
Taking differences of residues gives an exact sequence of
$B_{\mathfrak m}$-modules
\[
  0\longrightarrow B_{\mathfrak m}
  \longrightarrow\bigoplus_i A_i
  \xrightarrow{\,\delta\,}\C^{r-1}\longrightarrow0,\qquad
  \delta((f_i))=(f_i(0)-f_1(0))_{i=2}^r .
\]
Indeed, this is the localization of the corresponding sequence of
graded rings and modules. The middle term has depth at least one,
since the maps $B_{\mathfrak m}\to A_i$ are surjective and each
$A_i$ is a positive-dimensional domain. The last term is nonzero of
depth zero. The depth lemma gives $\operatorname{depth}B_{\mathfrak m}=1$.
For the general depth formula for a nontrivial fiber product, see
Lescot \cite[Remark~3.3, pp.~233--234]{Lescot} and
\cite[Facts~2.1 and~2.2, pp.~1274--1275]{NSTV}.
Since $\dim B_{\mathfrak m}\geq4$, this local ring is neither
Cohen--Macaulay nor Gorenstein. It has several minimal primes,
so it is not normal.
Finally, $\sigma$ preserves $S$, since it maps the unique minimal
nonzero nilpotent orbit of each block onto that of the target block.
Because any nonzero point of $S$ is supported in a single block, any
$\sigma$-fixed nonzero point must lie in a block fixed by the induced
permutation. When no such block exists, we have $S(\C)^\sigma=\{0\}$.
\end{proof}

More generally, if the involution induces a permutation $\pi$ with
fixed indices, then
\[
S(\C)^\sigma=\{0\}\ \cup\
\bigcup_{\pi(i)=i}\iota_i\bigl(Y(V_i)(\C)^\sigma\setminus\{0\}\bigr).
\]
Here a fixed block contributes only if its cone contains a nonzero
fixed point. When all $n_i=n$, the projectivization of $S$ is the
disjoint union of $r$ copies of $G_n=\PP(Y_n)$, since the affine
components meet only at the origin. Thus
$\deg\PP(S)=r\deg G_n=re_n$, where $e_n$ is given in \eqref{eq:degree}.

\subsection{Three-dimensional blocks and boundary cases}\label{sec:lowblocks}
We return to $S_{3,5}$ in the introduction. Write $a,b,c$ for
the coordinates of the first block and $y_1,\ldots,y_{10}$ for those
of the second. By \eqref{eq:block-restricted-ideal},
\[
  \mathcal I_{S_{3,5}}=(a,b,c)^2+I_5 A+(a,b,c)(y_1,\ldots,y_{10}).
\]
We obtain
\[
  \C[S_{3,5}]=R_5\oplus\C a\oplus\C b\oplus\C c,\qquad
  \Hilb_{\C[S_{3,5}]}(z)=H_5(z)+3z .
\]
Here the first equality is one of graded vector spaces. The last
three summands form the nilradical. In particular, the local ring
at the origin has depth zero by Theorem~\ref{thm:nilradical}\textup{(B3)}.
Every nonzero nilpotent element of $\mathfrak s_3$ has Jordan type
$(3)$ in the standard representation. Its square is nonzero.
This explains why the first block contributes only the origin to
the point set, although $\Spec D_3$ has length four.

For the decomposition $9=4+5$ we obtain
\[
 \C[Y_9\cap(\mathfrak s_4\oplus\mathfrak s_5)]
 \simeq Q\times_\C Q\times_\C R_5 .
\]
Here each of the two simple ideals of $\mathfrak s_4$ contributes
one irreducible component.

If all $n_i\leq3$, then $K$ is the square of the maximal ideal of
the origin. For the two-block decompositions $(2,3)$ and $(3,3)$
we get lengths five and seven, respectively. These two cases also
follow from Panyushev's results. Indeed, let $\iota$ be the
involution with fixed algebra $\mathfrak h$ and write $\mathfrak p$
for its $(-1)$-eigenspace. As both blocks have size at most three,
the minimal nonzero orbit misses $\mathfrak h$. These are the pairs
$(\mathfrak{sp}_4,\mathfrak{gl}_2)$ and
$(\mathfrak{sl}_4,\mathfrak{so}_4)$, respectively, in the
classification of \cite[Example~4.2 and Theorem~4.3, pp.~606--607]{Panyushev}. By
\cite[Proposition~5.4, p.~612]{Panyushev}, the projection of $Y_N$
to $\mathfrak p$ is the categorical quotient by $-\iota$ onto its
image. The product of any two linear coordinates on $\mathfrak h$,
extended by zero on $\mathfrak p$, is invariant under $-\iota$.
It descends to a function vanishing at the origin of the image,
and hence vanishes on the scheme-theoretic fiber over zero.
No nonzero linear form on $\mathfrak h$ vanishes on this fiber
as a scheme, since $I_N$ is homogeneous with no linear terms.

For the Cartan subalgebra of $\mathfrak s_{2m}$ given by $m$ blocks
of size two, $m\geq3$, we obtain
$\C[t_1,\ldots,t_m]/(t_1,\ldots,t_m)^2$, in agreement with
\cite[Theorem~2.2, p.~1812]{Shlykov}. Adding one block of size one
gives the same ring for a Cartan subalgebra of $\mathfrak s_{2m+1}$
for all $m\geq2$.

\subsection{Matrix realization and complexification}\label{sec:matrix}
Let $n\geq5$. We use the matrix realization
\[
\so^*(2n)=\left\{\begin{pmatrix}a&b\\-\bar b&\bar a\end{pmatrix}:
a^*=-a,\ b^t=-b\right\}.
\]
Here $a^*=\bar a^t$. The matrices $X$ in this realization satisfy
\[
 X^tJ+JX=0,\qquad J=\begin{pmatrix}0&I\\I&0\end{pmatrix}.
\]
Thus the complexification is $\so(J)\simeq\so(2n,\C)$.
Complex conjugation $\tau(X)=\bar X$ commutes with the Cartan
involution $\vartheta(X)=-X^*$. In this realization,
\[
\vartheta\begin{pmatrix}a&b\\-\bar b&\bar a\end{pmatrix}
=\begin{pmatrix}a&-b\\\bar b&\bar a\end{pmatrix}.
\]
The fixed space of $\vartheta\tau$ consists of the matrices with
$a=\bar a$ and $b=-\bar b$, and is therefore exactly \eqref{eq:block}.
In particular, $\g_+(2n)$ is a symmetric subalgebra of $\so^*(2n)$.

\begin{proposition}\label{prop:iso}
The map
\[
  \Phi:\g_+(2n)\longrightarrow(\mathfrak s_n)_\R,\qquad
  X(A_0,B_0)\longmapsto A_0+iB_0
\]
is an isomorphism of real Lie algebras. In particular,
\[
\dim_\R\g_+(2n)=n(n-1),\quad
\g_+(2n)\otimes_\R\C\simeq\mathfrak s_n\oplus\mathfrak s_n.
\]
\end{proposition}
\begin{proof}
Every complex skew-symmetric matrix can be written uniquely as
$u=A_0+iB_0$ with $A_0,B_0$ real skew-symmetric. By direct calculation,
we have
\[
[X(A_0,B_0),X(C_0,D_0)]
=X([A_0,C_0]-[B_0,D_0],[A_0,D_0]+[B_0,C_0]),
\]
whose image under $\Phi$ is $[A_0+iB_0,C_0+iD_0]$. Thus $\Phi$ is an
isomorphism of real Lie algebras. For the block diagonalization, we set
\[
P=\frac1{\sqrt2}\begin{pmatrix}I&I\\I&-I\end{pmatrix},
\quad\text{so that}\quad
P^tP=I,\quad P^tJP=\operatorname{diag}(I,-I),
\]
and we get
\[
P^{-1}X(A_0,B_0)P=\operatorname{diag}(A_0+iB_0,A_0-iB_0).
\]
Thus $P$ identifies $\so(J)$ with $\so(\operatorname{diag}(I,-I))$.
The two diagonal blocks are skew-symmetric for $I$ and $-I$,
respectively. After complexification we may take $A_0,B_0$ to be
arbitrary complex skew-symmetric matrices. Putting
$u=A_0+iB_0$ and $v=A_0-iB_0$, we have
\[
      A_0=(u+v)/2,\qquad B_0=(u-v)/(2i).
\]
Hence $u$ and $v$ vary independently in $\mathfrak s_n$.

Conjugation with respect to the real form $\g_+(2n)$ sends
$(A_0,B_0)$ to $(\bar A_0,\bar B_0)$. In block coordinates this gives
\[
  \sigma(u,v)=(\bar A_0+i\bar B_0,\bar A_0-i\bar B_0)=(\bar v,\bar u).
\]
The involution $\vartheta\tau$ used to define $\g_+(2n)$ acts
as the identity on that real algebra, and its complex-linear
extension fixes both blocks pointwise.
\end{proof}

Under $\Phi$, the connected inner automorphism group of $\g_+(2n)$
and the complex adjoint group of $\mathfrak s_n$ have the same
orbits, since both actions are generated by
$\exp(\operatorname{ad}u)$ with $u\in\mathfrak s_n$.
Consequently, the minimal nonzero nilpotent orbit in $\g_+(2n)$
is identified with the minimal nonzero complex nilpotent orbit
$\mathcal O_{\min}$ in $\mathfrak s_n$, viewed as a real manifold
\cite[Fact~2.1(iii), p.~251]{Okuda}.
Its real dimension is therefore
\[
    2\dim_\C\mathcal O_{\min}=2(2n-6)=4n-12.
\]

\subsection{Intrinsic orbits versus ambient intersections}\label{sec:ambient}
Denote by $\OO_{\mathrm{amb}}$ the minimal nonzero nilpotent orbit
in the complexification $\so(2n,\C)$ of $\so^*(2n)$.

\begin{proposition}\label{prop:ambient}
In the embedding \eqref{eq:block}, for $n\geq5$ we have the
following equalities of sets in $\so(2n,\C)$
\[
 \OO_{\mathrm{amb}}\cap\g_+(2n)=\varnothing,\qquad
 Y_{2n}(\C)\cap\g_+(2n)=\{0\}.
\]
In the coordinates of Proposition~\ref{prop:iso}, the
scheme-theoretic intersection with the complexified subalgebra is
\[
Y_{2n}\cap(\g_+(2n)\otimes_\R\C)
=(Y_n\times\{0\})\cup(\{0\}\times Y_n)=U_n .
\]
Every element of the intrinsic minimal nonzero real nilpotent orbit
has Jordan type $(2^4,1^{2n-8})$ in the ambient representation.
\end{proposition}
\begin{proof}
By \eqref{eq:rankcone}, the nonzero points of $Y_{2n}$ have rank
two and square zero. For $X(A_0,B_0)\in\g_+(2n)$, put $u=A_0+iB_0$.
Proposition~\ref{prop:iso} gives
\[
\operatorname{rank}_{\C}X(A_0,B_0)
=\operatorname{rank}_{\C}u+\operatorname{rank}_{\C}\bar u
=2\operatorname{rank}_{\C}u.
\]
Since every nonzero skew-symmetric matrix has even rank at least two, we
see that every nonzero point of $\g_+(2n)$ has ambient rank at least
four, so both real intersection statements follow.

In the complexified subalgebra, the blocks $u,v\in\mathfrak s_n$ are
independent. A nonzero matrix $\operatorname{diag}(u,v)$ has rank two
and square zero if and only if one block vanishes and the other lies in
the minimal nilpotent orbit of $\mathfrak s_n$. By
Corollary~\ref{thm:blocks}(i), the intersection is reduced with
coordinate ring $R_n\times_{\C}R_n$, so the equality holds
scheme-theoretically. Finally, if $X(A_0,B_0)$ lies in the intrinsic
minimal real orbit, then $u^2=0$ and $\operatorname{rank}u=2$. Hence
$X(A_0,B_0)$ is square-zero of ambient rank four, and its Jordan
partition is $(2^4,1^{2n-8})$.
\end{proof}

\section{The complex Hilbert series}\label{sec:hilbert}
For $n\geq5$, \eqref{eq:cartan} gives
$H_n(z)=\sum_{k\geq0}\dim V(k\theta)z^k$. The universal formula of
Matsuo and Veselov \cite[Theorem~1.1, Eq.~(5), p.~5125]{MV}
specializes to
\begin{equation}\label{eq:H}
H_n(z)=\sum_{k\geq0}
\left(1+\frac{2k}{n-3}\right)
\frac{(n-3)_k(n-4)_k(n/2)_k}
{(2)_k((n-4)/2)_k\,k!}\,z^k,
\end{equation}
where $(a)_0=1$ and $(a)_k=a(a+1)\cdots(a+k-1)$.
The Vogel parameters are $(\alpha,\beta,\gamma)=(-2,4,n-4)$
\cite[Table~1, p.~5124]{MV}. Thus the upper parameters are
$n-3,n-4,n/2$ and the lower ones are $2,(n-4)/2$.
For $G_n=\PP(Y_n)$, the dimension and degree in
\cite[Table~2, p.~5125]{MV} take the form
\begin{equation}\label{eq:degree}
 \dim G_n=2n-7,\qquad e_n:=\deg G_n=
 \frac{8(2n-7)!}{(n-2)(n-3)!(n-4)!}.
\end{equation}
Using $(2)_k=(k+1)!$ in \eqref{eq:H}, we obtain
\begin{equation}\label{eq:c}
c_{n,k}:=\dim(R_n)_k=
\frac{(2k+n-3)(2k+n-4)(2k+n-2)}
{(n-3)(n-4)(n-2)}
\frac{(n-3)_k(n-4)_k}{(k+1)!\,k!}.
\end{equation}
Here
\[
\frac{(n/2)_k}{((n-4)/2)_k}
=\frac{(2k+n-4)(2k+n-2)}{(n-4)(n-2)}.
\]
In particular, $c_{n,0}=1$ and $c_{n,1}=\binom n2$.
In Appendix~\ref{app:verification}, we derive \eqref{eq:c} directly
from the Weyl dimension formula, recover the degree \eqref{eq:degree}
from its leading coefficient, and determine the numerator of $H_n(z)$
used in Appendix~\ref{app:examples}.

\section{Restriction of scalars and complexification}
\label{sec:restriction}

Let $n\geq5$ and let $Z_n$ be the real Zariski closure of the
minimal nonzero nilpotent orbit in $\g_+(2n)$. By
Proposition~\ref{prop:iso}, $\Phi$ maps this orbit onto
$Y_n(\C)\setminus\{0\}$. We shall determine the real ideal of
the orbit by writing the equations of $Y_n$ in real and imaginary
parts.

By Lemma~\ref{lem:quadrics}, the defining ideal of $Y_n$ admits
homogeneous generators $f_\ell$ with real coefficients.
In real skew-symmetric coordinates the equations $f_\ell=0$ have
only the zero solution. Indeed, the image of a square-zero
skew-symmetric matrix is totally isotropic, and the form on $\R^n$
is positive definite. To obtain $Y_n(\C)$ as a set of real points
we use the restriction of scalars $\Res_{\C/\R}Y_n$
\cite[Tag~05Y8]{Stacks}.

Put $N=\binom n2$ and write $z_j=x_j+iy_j$.
Decompose
$f_\ell(x+iy)=g_\ell(x,y)+ih_\ell(x,y),$
where $g_\ell,h_\ell\in\R[x,y]$, and set
\[
    A_n=\R[x_1,\ldots,x_N,y_1,\ldots,y_N]/
    (g_\ell,h_\ell)_\ell.
\]
The homogeneity of the $f_\ell$ induces a natural
grading on $A_n$.
For every commutative $\R$-algebra $D$, the decomposition
$D\otimes_\R\C\simeq D\oplus iD$ gives a natural bijection
\[
    (\Spec A_n)(D)\simeq Y_n(D\otimes_\R\C).
\]
Thus $\Spec A_n$ represents $\Res_{\C/\R}Y_n$,
independently of the chosen ideal generators.

\begin{lemma}\label{lem:density}
Let $W$ be a geometrically integral affine variety over $\R$.
If a Zariski open subset $W^\circ$ contains a smooth real point,
then $W^\circ(\R)$ is Zariski dense in $W$.
\end{lemma}

\begin{proof}
Write $W=\Spec A$. Choose a smooth real point $p\in W^\circ$ and
$f\in A$ with $p\in D(f)\subseteq W^\circ$. The affine variety
$D(f)=\Spec A[t]/(tf-1)$ is integral and has a nonsingular real
point above $p$. By \cite[Proposition~3.3.16, p.~69]{BCR}, its
defining prime ideal in an affine embedding is the ideal of its
real points. Hence $D(f)(\R)$ is Zariski dense in $D(f)$.
Since $D(f)$ is a nonempty open subset of the irreducible variety
$W$, the assertion follows.
\end{proof}

\begin{lemma}\label{lem:restriction}
There is a graded $\C$-algebra isomorphism
$A_n\otimes_\R\C\simeq R_n\otimes_\C R_n,$
with total grading on the right.
Moreover, $\Spec A_n=Z_n$ under the identification $\Phi$.
Consequently,
$(Z_n)_\C\simeq Y_n\times Y_n$
with real structure $\sigma(u,v)=(\bar v,\bar u)$.
\end{lemma}

\begin{proof}
After base change to $\C$, we make the invertible linear change of
variables $z_j=x_j+iy_j$ and $w_j=x_j-iy_j$, which gives
$f_\ell(z)=g_\ell+ih_\ell$ and $f_\ell(w)=g_\ell-ih_\ell$.
Hence, in the complex polynomial ring, we have
$(g_\ell,h_\ell)_\ell=(f_\ell(z),f_\ell(w))_\ell$, and therefore
\[
    A_n\otimes_\R\C
    \simeq \C[z,w]/(f_\ell(z),f_\ell(w))_\ell\simeq R_n\otimes_\C R_n.
\]
This change of variables preserves degree and transforms complex
conjugation into $(z,w)\mapsto(\bar w,\bar z)$, matching the
compatibility of Weil restriction with base change
\cite[Tag~05YC]{Stacks}.

Set $W=\Spec A_n$. Since $Y_n$ is integral, $Y_n\times Y_n$ is
integral, so $W$ is geometrically integral. For any nonzero
$u\in Y_n(\C)$, the corresponding real point of $W$ becomes
$(u,\bar u)$ after base change. Both components are smooth points of
$Y_n$, so this real point is smooth by descent of smoothness.
By Lemma~\ref{lem:density}, we see that $(W\setminus\{0\})(\R)$ is
Zariski dense in $W$. Under $\Phi$, this locus corresponds to
$Y_n(\C)\setminus\{0\}$, which is the intrinsic minimal nonzero
nilpotent orbit from Section~\ref{sec:orthogonal}.
Since $W$ is reduced, its defining ideal coincides with the real
vanishing ideal of the orbit, and we get $W=Z_n$ under $\Phi$.
\end{proof}

Since scalar extension preserves graded dimensions,
Lemma~\ref{lem:restriction} gives
\[
    \dim_\R(A_n)_k=\sum_{j=0}^k c_{n,j}c_{n,k-j},
    \quad
    \Hilb_{A_n}(z)=H_n(z)^2.
\]
With the total grading, $(\Proj A_n)_\C$ is the join of two copies
of $G_n$ in complementary projective linear subspaces. Indeed, any
point $[u:v]$ with $u,v\ne0$ lies on the line joining $[u:0]$ and
$[0:v]$, and the whole line belongs to $\PP(Y_n\times Y_n)$.
The Segre embedding would give the diagonal subring
$\bigoplus_{k\geq0}(R_n)_k\otimes_\C(R_n)_k$.
For secants of a single adjoint variety, see
\cite[Section~3, pp.~599--605]{Panyushev}.

\section{Comparison of the constructions}
\label{sec:comparison}

\subsection{Two equal blocks}
Let $n\geq5$. In the coordinates of Proposition~\ref{prop:iso}, put
\[
S:=Y_{2n}\cap(\mathfrak s_n\oplus\mathfrak s_n)=U_n,
\quad
W_n:=(Z_n)_{\C},
\quad
d_n:=2n-6,
\]
where the intersection is scheme-theoretic.
We call a nonzero nilpotent orbit \emph{closure-minimal} if its
Zariski closure contains no other nonzero orbit. For real orbits
we use the real points of the real Zariski closure.

\begin{proposition}\label{prop:comparison}
The reduced union of the closures of the closure-minimal
nonzero nilpotent orbits in $\mathfrak s_n\oplus\mathfrak s_n$ is
\[
   S=U_n=(Y_n\times\{0\})\cup(\{0\}\times Y_n)
      =\operatorname{Sing}(W_n)_{\rm red}.
\]
The two schemes $U_n$ and $W_n$ have the invariants given in
Table~\ref{tab:comparison}, where $e_n=\deg G_n$ and
$\Delta_{\mathrm{conj}}Y_n=\{(u,\bar u):u\in Y_n(\C)\}$.
The projective dimension and degree of $\Proj\R[Z_n]$ are those
of $\PP(W_n)$.
\end{proposition}

\begin{table}[htbp]
\caption{The ambient intersection and the complexified real orbit closure}
\label{tab:comparison}
\centering
\small
\renewcommand{\arraystretch}{1.15}
\begin{tabular}{@{}lcc@{}}
\toprule
Invariant & $S=U_n$ & $W_n$\\
\midrule
Coordinate ring
& $R_n\times_{\C}R_n$
& $R_n\otimes_{\C}R_n$\\
Affine dimension over $\C$
& $d_n$ & $2d_n$\\
Hilbert series
& $2H_n-1$ & $H_n^2$\\
Projective dimension
& $d_n-1$ & $2d_n-1$\\
Projective degree
& $2e_n$ & $e_n^2$\\
$\sigma$-fixed points
& $\{0\}$ & $\Delta_{\mathrm{conj}}Y_n$\\
Reduced singular locus
& $\{0\}$ & $U_n$\\
\bottomrule
\end{tabular}
\end{table}

\begin{proof}
Adjoint orbits in a direct sum are products.
Since the closure of every nilpotent orbit contains
the origin, an orbit with two nonzero components is
not closure-minimal. Moreover, the closure of every
nonzero nilpotent orbit in $\mathfrak s_n$ contains
its unique minimal nonzero nilpotent orbit.
Denoting the latter by $\mathcal O_{\min}^{(n)}$, we find that
the closure-minimal nonzero nilpotent orbits are
$\mathcal O_{\min}^{(n)}\times\{0\}$ and
$\{0\}\times\mathcal O_{\min}^{(n)}.$
By Corollary~\ref{thm:blocks}, the reduced union of their closures
agrees scheme-theoretically with $S$, and we get the fiber-product
description. From Lemma~\ref{lem:restriction}, we obtain the product
description of $W_n$ and its coordinate ring.

Here, the fixed-point condition is $v=\bar u$. In $U_n$, at least one
component vanishes, so both must vanish. In $W_n$, this condition gives
the conjugate diagonal.

Since scalar extension preserves graded dimensions, the total grading on
the tensor product gives $H_n^2$, while the common constant term in the
fiber product gives $2H_n-1$. Write
\[
H_n(z)=\frac{Q_n(z)}{(1-z)^{d_n}},
\quad Q_n(1)=e_n>0.
\]
Comparing pole orders and leading coefficients at $z=1$, we get the
asserted projective dimensions and degrees. Because
$(\Proj\R[Z_n])_{\C}\simeq\PP(W_n)$ and projective dimension and
degree are invariant under field extension, the statements over $\R$
follow as well.

Finally, $Y_n$ is smooth off zero, whereas
$\dim T_0Y_n=\binom n2>d_n$. Since
$T_{(u,v)}W_n=T_uY_n\oplus T_vY_n$, a point $(u,v)$ of $W_n$
is singular precisely when $u=0$ or $v=0$. Both axes are reduced,
which proves the asserted equality with the reduced singular locus.
\end{proof}

In particular, the smooth locus of $W_n$ is the single orbit
$\mathcal O_{\min}^{(n)}\times\mathcal O_{\min}^{(n)}$.
The real form of $U_n$ defined by $\sigma$ has Krull dimension
$d_n$, although its only real point is the origin.

\subsection{Several pairs of blocks}
We now return to a general orthogonal block decomposition
$V=\bigoplus_{i=1}^r V_i$ with $n_i=\dim V_i\geq5$.
Put
\[
N=\sum_{i=1}^r n_i,\quad
\mathfrak h=\bigoplus_{i=1}^r\so(V_i),
\quad
S:=Y_N\cap\mathfrak h,
\]
where the intersection is again scheme-theoretic.
Let $Y(V_i)$ denote the minimal nilpotent cone of $\so(V_i)$
and $\iota_i$ its block inclusion.

In this setting, we distinguish two notions of minimality.
Let $U_{\mathrm{cl}}$ be the reduced union of the closures
of all closure-minimal nonzero nilpotent orbits in
$\mathfrak h$.
By Corollary~\ref{thm:blocks} (and trivially for $r=1$),
\[
U_{\mathrm{cl}}=\bigcup_{i=1}^r\iota_i(Y(V_i))=S,
\quad
\Hilb_{\C[U_{\mathrm{cl}}]}(z)
=\sum_{i=1}^rH_{n_i}(z)-(r-1).
\]
Let $U_{\mathrm{dim}}$ be the reduced union
of the closures of nilpotent orbits of smallest positive
dimension. Put
$
I_{\min}:=\{i:n_i=\min_j n_j\}.$
Then
\[
U_{\mathrm{dim}}=\bigcup_{i\in I_{\min}}\iota_i(Y(V_i)),
\quad
\Hilb_{\C[U_{\mathrm{dim}}]}(z)
=\sum_{i\in I_{\min}}H_{n_i}(z)-(|I_{\min}|-1).
\]
Indeed, a closure-minimal nonzero nilpotent orbit is
supported on exactly one simple summand, where it is
the minimal nonzero nilpotent orbit of dimension
$2n_i-6$. Consequently,
$U_{\mathrm{dim}}\subseteq U_{\mathrm{cl}}=S,$
with equality if and only if all block dimensions
are equal.

Let $\sigma$ be a conjugate-linear involutive Lie automorphism of
$\mathfrak h$. It permutes the simple ideals. Since $\binom n2$
is strictly increasing for $n\geq5$, two exchanged ideals have the
same block size $m$. Choose an isomorphism $\phi$ from the first
ideal to $\mathfrak s_m$. On the second ideal take
$x\mapsto\overline{\phi(\sigma x)}$, which is complex-linear.
In these coordinates $\sigma(u,v)=(\bar v,\bar u)$.

\begin{proposition}\label{prop:multipair}
Suppose that $\sigma$ exchanges the blocks in $s\geq1$ pairs
and fixes no block. Then
\[
\mathfrak h
\simeq\bigoplus_{j=1}^s
(\mathfrak s_{m_j}\oplus\mathfrak s_{m_j}),
\quad m_j\geq5.
\]
Its fixed real algebra is
$\mathfrak h_\R:=\mathfrak h^\sigma
\simeq\bigoplus_{j=1}^s\so(m_j,\C)_\R.$

Let $Z^{(j)}$ be the real Zariski closure of the minimal
nonzero nilpotent orbit in the $j$th real summand,
embedded in $\mathfrak h_\R$, and put
$Z_{\mathrm{cl}}:=\bigcup_{j=1}^s Z^{(j)}$
with its reduced structure.

Then $Z_{\mathrm{cl}}$ is the reduced union of the real
Zariski closures of all closure-minimal nonzero real
nilpotent orbits, and
\[
\R[Z_{\mathrm{cl}}]\simeq
\R[Z^{(1)}]\times_\R\cdots\times_\R\R[Z^{(s)}],
\quad
\Hilb_{\R[Z_{\mathrm{cl}}]}(z)
=\sum_{j=1}^sH_{m_j}(z)^2-(s-1).
\]
For the ambient intersection $S$, one has
\[
\Hilb_{\C[S]}(z)
=2\sum_{j=1}^sH_{m_j}(z)-(2s-1),
\quad
S(\C)^\sigma=\{0\}.
\]
Moreover,
\[
   \operatorname{Sing}\bigl((Z_{\mathrm{cl}})_\C\bigr)_{\rm red}=S .
\]
The reduced union of the real Zariski closures of nilpotent orbits
of smallest positive dimension is obtained by retaining only the
indices with $m_j=\min_k m_k$.
\end{proposition}
\begin{proof}
Each exchanged pair is the complexification of its fixed real algebra,
which is isomorphic to $\so(m_j,\C)_\R$. Applying
Lemma~\ref{lem:restriction} to this realification, we get
\[
(Z^{(j)})_\C\simeq Y_{m_j}\times Y_{m_j},
\quad
\Hilb_{\R[Z^{(j)}]}(z)=H_{m_j}(z)^2.
\]

In each real summand the orbits are the complex adjoint orbits
viewed as real manifolds. A complex orbit is open in its Zariski
closure and is Euclidean dense there. Since real polynomials are
continuous, the real Zariski closure of any nonzero nilpotent orbit
in this summand contains both the minimal nonzero orbit and zero.

Orbits in a direct sum are products. If at least two components
are nonzero, we can let all but one of them tend to zero, keeping
that one fixed. The resulting nonzero orbit lies in the real
Zariski closure of the given orbit. On the other hand, by
Lemma~\ref{lem:restriction}, $Z^{(j)}(\R)$ consists of the minimal
orbit in the $j$th summand and zero. Thus the closure-minimal
orbits are precisely the minimal orbits of the individual summands.

Restriction embeds $\R[Z_{\mathrm{cl}}]$ in
$\prod_j\R[Z^{(j)}]$ since $I(Z_{\mathrm{cl}})=\bigcap_j I(Z^{(j)})$.
Its image consists of the tuples with a common constant term $c$.
Indeed, subtract $c$ from each entry and lift the difference to a
polynomial in its own block variables with zero constant term.
As the summands are complementary, the sum of these lifts plus $c$
restricts to the given tuple. This proves the fiber product formula
and gives the Hilbert series. The assertions about $S$ follow from
Corollary~\ref{thm:blocks}.

Since extension of scalars preserves finite intersections of ideals,
the complexification of the union is the union of the products
$Y_{m_j}\times Y_{m_j}$ in complementary summands. Away from zero,
each point belongs to just one product. By
Proposition~\ref{prop:comparison}, its singular points there lie on
the two punctured axes. The origin is singular as well, since it is
in their closure. This proves the formula for the reduced singular
locus. Finally, the minimal orbit in the $j$th real summand has
real dimension $4m_j-12$, which proves the last assertion.
\end{proof}

\begin{remark}
The assumption $m_j\geq 5$ ensures that each orthogonal
block is simple. The case $m_j=4$ can be treated by
decomposing $\mathfrak{so}(4,\C)$ into its two simple
$\mathfrak{sl}_2$-ideals. In contrast, for $m_j=3$,
the intrinsic minimal nilpotent cone is two-dimensional,
whereas the reduction of $\Spec D_3$ is a point.
\end{remark}

\section{Jacobian minors of a product of cones}\label{sec:fitting}

For two equal blocks of size at least five, Proposition~\ref{prop:comparison} recovers the
intersection from the singular points of a product. We now ask
which minors of the Jacobian recover the intersection for several
blocks.

Suppose that all $n_i\geq4$. For each $n_i\geq5$ take the cone
$Y(V_i)$, and for each $n_i=4$ take the two $\mathfrak{sl}_2$
nilpotent cones separately. Denote the resulting cones by
$X_1,\ldots,X_t$, with $X_j\subset\mathfrak g_j$, where
$\mathfrak g_j$ is the corresponding simple ideal of $\mathfrak h$.
Let $t\geq2$ and put
\[
  X=\prod_{j=1}^t X_j,\qquad
  R=\bigotimes_{j=1}^t\C[X_j],\qquad
  M=\dim\mathfrak h,\qquad
  \gamma_j=\dim\mathfrak g_j-\dim X_j .
\]
Here we take the product of \emph{all} the individual cones.
For several exchanged pairs, $(Z_{\rm cl})_\C$ in
Proposition~\ref{prop:multipair} is the union of the products
within the pairs.

Let $\mathfrak m_j$ be the extension to $R$ of the homogeneous
maximal ideal of $\C[X_j]$. Theorem~\ref{thm:allblocks} identifies
$S$ with the reduced union of the coordinate axes in $X$, with ideal
\[
          I_X(S)=\sum_{i<j}\mathfrak m_i\mathfrak m_j .
\]
For each $X_j$, let $B_j=\C[X_j]$ and let $\Theta_j$ be the
Jacobian matrix of a basis of the quadratic part of its defining
ideal. These quadrics generate the ideal. Denote by $F_b$ the ideal
of the $b\times b$ minors of $\operatorname{diag}(\Theta_1,\ldots,\Theta_t)$
in $R$. We use the convention that the minor of size zero is $1$.
The presentation of the module of differentials gives
\[
  F_b=\operatorname{Fitt}_{M-b}(\Omega^1_{R/\C}),\qquad
  V(F_b)(\C)=\{x\in X(\C):\dim T_xX>M-b\}.
\]
In particular, $F_b$ is independent of the bases
\cite[Lemma~15.8.2]{Stacks}.

\begin{theorem}\label{thm:fitting}
Number the cones so that $\gamma_1\leq\cdots\leq\gamma_t$.
For $1\leq b\leq\sum_j\gamma_j$ we have
\begin{equation}\label{eq:fitting}
 F_b=\sum_{\substack{a_1+\cdots+a_t=b\\0\leq a_j\leq\gamma_j}}
            \mathfrak m_1^{a_1}\cdots\mathfrak m_t^{a_t}.
\end{equation}
In particular,
\[
   \sqrt{F_b}=I_X(S)
   \quad\Longleftrightarrow\quad
   \gamma_t<b\leq\gamma_1+\gamma_2 .
\]
Equality $F_b=I_X(S)$ holds precisely when $b=2$ and all
$\gamma_j=1$.
\end{theorem}

\begin{proof}
We first compute the minors on one cone. Write $\mathfrak n_j=(B_j)_{>0}$.
We claim that
\begin{equation}\label{eq:onecone}
     I_a(\Theta_j)B_j=\mathfrak n_j^a
       \qquad (1\leq a\leq\gamma_j).
\end{equation}
Here $I_a$ denotes the ideal of minors of size $a$. Since the
punctured cone is a smooth orbit, the rank there is $\gamma_j$.
Thus some $a\times a$ minor is nonzero in $B_j$. All these minors
have degree $a$.

Let $f$ be the column of the chosen quadrics. For $g$ in the
adjoint group, the invariance of the space of quadrics gives
$f(gx)=C_g f(x)$ for an invertible constant matrix $C_g$.
Differentiating, we get
$\Theta_j(gx)=C_g\Theta_j(x)g^{-1}$, where $g$ acts in the adjoint
representation. By the Cauchy--Binet formula, the minors span an
invariant subspace of $(B_j)_a$. This space of forms is irreducible
by \eqref{eq:cartan}. For the $\mathfrak{sl}_2$ cone it is the
irreducible space of binary forms of degree $2a$, as is also seen
from the parametrization $(s^2,t^2,st)$ of the conic cone.
The minors therefore span $(B_j)_a$. Since $B_j$ is generated in
degree one, this proves \eqref{eq:onecone}. For $a>\gamma_j$ the
minors vanish on the dense smooth orbit and hence in $B_j$.

For the product we use the direct sum and base change formulas
for Fitting ideals \cite[Lemma~15.8.4(2),(3)]{Stacks}. We have
\[
      \Omega^1_{R/\C}\simeq
       \bigoplus_{j=1}^t\bigl(\Omega^1_{B_j/\C}\otimes_{B_j}R\bigr).
\]
Equivalently, a nonzero minor of the block diagonal matrix must use
the same number $a_j$ of rows and columns from each block. It is then
a product of the corresponding minors, up to sign. Every such product
occurs, which proves \eqref{eq:fitting}.

The rank at $x=(x_1,\ldots,x_t)$ is $\sum_{x_j\ne0}\gamma_j$,
since all the entries of $\Theta_j$ vanish at zero. The largest
rank on $S$ is $\gamma_t$, and the smallest rank off $S$ is
$\gamma_1+\gamma_2$. Both ranks occur. This proves the assertion on
radicals. Finally, the initial degrees of $F_b$ and $I_X(S)$ are
$b$ and two, respectively. Indeed, a product in \eqref{eq:fitting}
has a nonzero element of degree $b$ for every admissible choice of
the $a_j$. Equality requires $b=2$ and $\gamma_t<2$, and the
converse follows at once from \eqref{eq:fitting}.
\end{proof}

It is important here that \eqref{eq:onecone} holds in $B_j$.
For comparison, let $J$ be an ideal of height $r\geq2$ generated
by quadrics in a polynomial ring, and let $\Theta$ be its Jacobian
matrix. Write $\mathfrak n$ for the homogeneous maximal ideal.
Nasrollah Nejad and Zaare-Nahandi ask whether
$I_r(\Theta)=\mathfrak n^r$ whenever $I_r(\Theta)$ is
$\mathfrak n$-primary \cite[Conjecture~2.6, p.~294]{NZ}.
They treat the case where $J$ is generated by the $2$-minors of
a $2\times n$ matrix of linear forms
\cite[Theorem~2.3, p.~291, and Remark~2.5, p.~294]{NZ}.
In \eqref{eq:onecone} we take minors of every size up to the
codimension and compute their images modulo the equations of the
cone.

For two equal blocks $n\geq5$, put $\gamma=\binom n2-(2n-6)$.
The ideal of the singular scheme of $W_n$, defined by the Jacobian
criterion, is
\[
   F_{2\gamma}=(\mathfrak m_1\mathfrak m_2)^\gamma
           = I_{W_n}(U_n)^\gamma .
\]
For $n=5$ the exponent is six. Thus even in this first case
the singular scheme is strictly larger than the reduced
intersection of Proposition~\ref{prop:comparison}.

For the block sizes $(5,5,6)$ the three codimensions are $6,6,9$,
so the minors of size $10$, $11$ or $12$ recover $S$ after
reduction. For $(5,5,7)$ the codimensions are $6,6,13$. A rank
bound admitting the third axis also admits the product of the
first two cones. Hence no single such bound gives $S$.

\subsection*{The comparison with ideals of Veronese type}
Put $P=\C[z_1,\ldots,z_t]$, $\mathfrak q=(z_1,\ldots,z_t)$ and
$\mathfrak m=\sum_j\mathfrak m_j$. For $1\leq b\leq\sum_j\gamma_j$
consider the ideal
\[
 V_b=(z^{\mathbf a}:|\mathbf a|=b,\ 0\leq a_j\leq\gamma_j)\subset P.
\]
This is an ideal of Veronese type. Put $c_j=\min(\gamma_j,b)$.
In the notation of Abdolmaleki, Herzog and Zhu
\cite[Section~4, p.~9]{AHZ}, this is $I_{\mathbf c,t,b}$ up to a
simultaneous permutation of the variables and their bounds.
We retain the order of Theorem~\ref{thm:fitting}.
For a monomial ideal $L\subset P$ put
\[
 L^R=\bigoplus_{z^{\mathbf u}\in L}R_{\mathbf u},\qquad
 R_{\mathbf u}=\bigotimes_{j=1}^t(B_j)_{u_j}.
\]
To compare this construction with the expansion of Bayati and
Herzog \cite[pp.~1783--1784]{BH}, put
$T=\bigotimes_j\operatorname{Sym}((B_j)_1)$ and let $N_j$ be the
ideal of $T$ generated by $(B_j)_1$. Their expansion $L^*$ replaces
each monomial $z^{\mathbf a}$ in a generating set of $L$ by
$\prod_j N_j^{a_j}$. Under the natural map $T\to R$ its image is
$L^R$.

We have $F_b=V_b^R$ by \eqref{eq:fitting}, since a product
$\prod_j\mathfrak m_j^{a_j}$ contains the whole component
$R_{\mathbf u}$ for $\mathbf u\geq\mathbf a$ and has zero
component otherwise. For polynomial rings, the expansion commutes
with ideal quotients by monomial ideals
\cite[proof of Lemma~1.1(v), pp.~1784--1785]{BH}.
We verify directly the identity needed on the cones.
\begin{equation}\label{eq:colontransfer}
       (L^R:_R\mathfrak m)=(L:_P\mathfrak q)^R.
\end{equation}
Indeed, both sides are multigraded. For $0\ne f\in R_{\mathbf u}$
and a nonzero linear form $\ell_j$ from the $j$th factor,
$\ell_j f\ne0$, since $R$ is a domain. Thus
$f\mathfrak m\subseteq L^R$ if and only if
$z_jz^{\mathbf u}\in L$ for every $j$. This proves
\eqref{eq:colontransfer}. The same argument applies to $T$.
Since $T_{\mathbf u}\to R_{\mathbf u}$ is surjective in each
multidegree, the quotient map $T/V_b^*\to R/F_b$ induces a
surjection on the socles at the origin.

For $b>1$, the criterion for $\mathfrak q\in\operatorname{Ass}(P/V_b)$
and the corresponding monomials follow from
Vl\u{a}doiu \cite[Proposition~3.1, p.~3388]{Vladoiu} by taking the
full set of indices. The entire monomial socle can be read off
from the formula of Abdolmaleki, Herzog and Zhu
\cite[Lemma~4.2, p.~10]{AHZ}. With $\mathbf e=(1,\ldots,1)$, it reads
\[
    (V_b:_P\mathfrak q)=V_b+I_{\mathbf c-\mathbf e,t,b-1}.
\]
The second summand is $J_1(V_b)$ in their notation
\cite[Section~2, p.~6, and Theorem~4.3(a), p.~10]{AHZ}.
The residue classes of its minimal monomial generators form a
basis of $(V_b:_P\mathfrak q)/V_b$.

\begin{corollary}\label{cor:socle}
For the integers $b$ in Theorem~\ref{thm:fitting}, we have
\[
  (0:_{R/F_b}\mathfrak m)
  \simeq\bigoplus_{\substack{u_1+\cdots+u_t=b-1\\0\leq u_j<\gamma_j}}
                \bigotimes_{j=1}^t (B_j)_{u_j}
\]
as multigraded modules for the product of the adjoint groups.
If $\gamma_t<b\leq\gamma_1+\gamma_2$, the origin is an embedded
associated point of $V(F_b)$ if and only if
$b-1\leq\sum_j(\gamma_j-1)$.
\end{corollary}

\begin{proof}
The generators above have $|\mathbf u|=b-1$ and $u_j<c_j$ for all
$j$. In this degree $u_j<c_j$ is equivalent to $u_j<\gamma_j$.
For $b=1$ the only generator is $1$.

One can also see these bounds directly. A monomial $z^{\mathbf u}$
belongs to $V_b$ if and only if $\sum_j\min(u_j,\gamma_j)\geq b$.
For a monomial outside $V_b$, multiplication by every variable
brings it into $V_b$ if and only if this sum is $b-1$ and each
$u_j<\gamma_j$.

By \eqref{eq:colontransfer}, each of these multidegrees contributes
the whole space $R_{\mathbf u}$ to the socle of $R/F_b$, and no
other multidegrees occur. Each space is nonzero and stable under
the product action.
The index set is nonempty exactly when $b-1\leq\sum_j(\gamma_j-1)$.
In the indicated range of $b$ the reduction is a union of
positive-dimensional axes. Thus the origin is embedded exactly
when the socle is nonzero.
\end{proof}

For instance, take two blocks of size five and $b=7$.
Since $\gamma_1=\gamma_2=6$, the monomial $z_1^3z_2^3$ gives a
socle element of $P/V_7$. In this bidegree the socle of $T/V_7^*$
has dimension $\binom{12}{3}^2=220^2$, whereas that of $R/F_7$
has dimension $c_{5,3}^2=84^2$ by \eqref{eq:c}.

Suppose now that $\gamma_t<b\leq\gamma_1+\gamma_2$. Put
$P_i=\sum_{j\ne i}\mathfrak m_j$, the ideal of the $i$th axis.
Then
\begin{equation}\label{eq:axiscomponents}
          F_b=\mathfrak m^b\ \cap\
                    \bigcap_{i=1}^t P_i^{\,b-\gamma_i}.
\end{equation}
For $V_b$ this decomposition, with a possibly redundant factor at
the origin, follows from Herzog and Vl\u{a}doiu
\cite[Theorem~8 and Observation~9, pp.~7--8]{HV}.
Bayati and Herzog \cite[Proposition~1.2, p.~1786]{BH} show that
expansion preserves primary decompositions in polynomial rings.
To check \eqref{eq:axiscomponents} in $R$, observe that the right
hand side requires $|\mathbf u|\geq b$ and
$\sum_{j\ne i}u_j\geq b-\gamma_i$ for each $i$.
These inequalities are necessary for membership in $F_b$.
They suffice if at most one $u_i$ exceeds its bound. If two bounds
are exceeded, their sum alone is at least $b$. Each $P_i^e$ is
$P_i$-primary. Indeed, each $P_i^k/P_i^{k+1}$ is free over the
domain $R/P_i=B_i$, by the grading in the other factors.
Multiplication by any element outside $P_i$ is therefore injective
on all these quotients, hence on $R/P_i^e$.

For example, with block sizes $(5,5,6)$ and $b=12$, we get
\[
 F_{12}=\mathfrak m^{12}\cap P_1^6\cap P_2^6\cap P_3^3 .
\]
The first factor is necessary, since a nonzero form of multidegree
$(4,4,3)$ belongs to the last three ideals and has total degree
$11$. Thus the origin is embedded in the scheme of minors, although
the block intersection itself is reduced.

\clearpage
\appendix
\section{Verification of the orthogonal Hilbert formula}\label{app:verification}
\subsection{Weyl dimension formula}
Put $m=\lfloor n/2\rfloor$, $\rho_i=(n-2i)/2$, and
$\lambda=(k,k,0,\ldots,0)=k\theta$.
The Weyl dimension formula (see \cite[Section~2.1, pp.~383--384]{LM}) takes
the following forms. For $n=2m$ it reads
\begin{equation}\label{eq:weylcheck}
\dim V(k\theta)=\prod_{1\leq i<j\leq m}
\frac{(\lambda_i+\rho_i)^2-(\lambda_j+\rho_j)^2}
{\rho_i^2-\rho_j^2}.
\end{equation}
For $n=2m+1$ it reads
\begin{equation}\label{eq:weylodd}
\dim V(k\theta)=
\left(\prod_{1\leq i<j\leq m}
\frac{(\lambda_i+\rho_i)^2-(\lambda_j+\rho_j)^2}
{\rho_i^2-\rho_j^2}\right)
\prod_{i=1}^m\frac{\lambda_i+\rho_i}{\rho_i}.
\end{equation}

The three groups of factors in \eqref{eq:weylcheck}
and~\eqref{eq:weylodd} are treated as follows. The pair $(1,2)$
contributes the factor $(2k+n-3)/(n-3)$. The pairs $(i,j)$ with
$i,j\geq3$ contribute one, because $\lambda_i=\lambda_j=0$ for such
indices. The remaining pairs $(1,j)$ and $(2,j)$ with $j\geq3$
contribute the product
\[
\prod_{j=3}^m
\frac{(k+j-1)(k+n-1-j)}{(j-1)(n-1-j)}
\frac{(k+j-2)(k+n-2-j)}{(j-2)(n-2-j)}.
\]
For odd $n$, we also have the short-root factor
$(2k+n-2)(2k+n-4)/((n-2)(n-4))$.
For fixed $i=1,2$, the two indices $j-i$ and $n-i-j$, as
$j$ runs from $3$ to $m$, range over the integers from $3-i$ to
$n-i-3$. If $n$ is odd, each occurs once. If $n$ is even, $m-i$
occurs twice and all other integers occur once. The two extra
factors in the even case give precisely the short-root factor
above. In either case the remaining product is
\[
  \prod_{i=1}^2\prod_{a=3-i}^{n-i-3}\frac{k+a}{a}
  =\frac{(n-3)_k(n-4)_k}{(2)_k(1)_k}.
\]
This proves \eqref{eq:c}, including $n=5$, where both products
over $a$ are empty.

\subsection{Hilbert polynomial and degree}
For $n=5$, equation \eqref{eq:c} gives
$c_{5,k}=(k+1)(2k+1)(2k+3)/3.$
For $n\geq6$, the coefficients are values of the polynomial
\begin{equation}\label{eq:polynomial}
\begin{split}
p_n(x)=
\frac{(2x+n-3)(2x+n-4)(2x+n-2)}
{(n-3)(n-4)(n-2)(n-4)!(n-5)!}\prod_{j=1}^{n-4}(x+j)\prod_{j=2}^{n-5}(x+j),
\end{split}
\end{equation}
where an empty product is one. Thus the Hilbert function agrees
with the Hilbert polynomial at every nonnegative integer.
Its degree is $2n-7$ and its leading coefficient is
$8/((n-2)(n-3)!(n-4)!)$.
Multiplication by $(2n-7)!$ proves \eqref{eq:degree}.

\begin{proposition}\label{prop:numerator}
Put $d_n=2n-6$. Then $H_n(z)=Q_n(z)/(1-z)^{d_n}$, where
\begin{equation}\label{eq:Q}
Q_n(z)=\sum_{j=0}^{d_n-1}
\left(\sum_{k=0}^j(-1)^{j-k}
\binom{d_n}{j-k}c_{n,k}\right)z^j,\quad Q_n(1)=e_n.
\end{equation}
\end{proposition}
\begin{proof}
Set $p_5(x)=(x+1)(2x+1)(2x+3)/3$ and use \eqref{eq:polynomial} for
$n\geq6$. Then $c_{n,k}=p_n(k)$ for every $k\geq0$ and
$\deg p_n=d_n-1$. Multiplying $H_n(z)$ by $(1-z)^{d_n}$, we get the
binomial convolution in \eqref{eq:Q}. For $j\geq d_n$, the coefficient
is a $d_n$th finite difference of a polynomial of degree $d_n-1$, so it
vanishes. Since $p_n(k)$ has leading term $e_n k^{d_n-1}/(d_n-1)!$, its
generating function has leading pole $e_n(1-z)^{-d_n}$ at $z=1$, and we
obtain $Q_n(1)=e_n$.
\end{proof}

\section{Examples and small-dimensional exceptions}\label{app:examples}
\subsection{Explicit numerators}
Formula \eqref{eq:Q} gives the following values.
\begin{center}
\begin{tabular}{cccl}
\toprule
$n$&$d_n$&$e_n$&$Q_n(z)$\\
\midrule
5&4&8&$1+6z+z^2$\\
6&6&20&$1+9z+9z^2+z^3$\\
7&8&56&$1+13z+28z^2+13z^3+z^4$\\
8&10&168&$1+18z+65z^2+65z^3+18z^4+z^5$\\
\bottomrule
\end{tabular}
\end{center}
For example,
\[
H_5(z)=\frac{1+6z+z^2}{(1-z)^4}
=1+10z+35z^2+84z^3+\cdots.
\]
The intrinsic real closure and the ambient intersection have series
\[
\begin{aligned}
 H_5(z)^2&=1+20z+170z^2+868z^3+\cdots,\\
 2H_5(z)-1&=1+20z+70z^2+168z^3+\cdots.
\end{aligned}
\]
The two series first differ in degree two, where the product has
$10^2$ additional mixed terms. The projective dimensions are seven
and three, and the degrees are $64$ and $16$, respectively.

\subsection{The cases \texorpdfstring{$n=3,4$}{n=3,4}}
For $n=3$, the nilpotent cone of
$\mathfrak s_3\simeq\mathfrak{sl}_2(\C)$ is the affine cone over
a smooth conic. Its coordinate ring is $Q$ and its Hilbert series is
\[
 h(z)=\frac{1-z^2}{(1-z)^3}=\frac{1+z}{(1-z)^2}.
\]
The nonzero orbit has real dimension four in $(\mathfrak s_3)_\R$.
Applying the change of variables $z=x+iy$, $w=x-iy$ to the conic
equation as in Lemma~\ref{lem:restriction} gives two copies of
that equation in disjoint variables. The cone is integral and
smooth off the origin, so Lemma~\ref{lem:density} applies as before.
The real orbit closure has series $h(z)^2$.

In $\mathfrak s_3\oplus\mathfrak s_3$, the reduced union of the two
intrinsic minimal orbit closures has series $2h(z)-1$. On the other
hand, the intersection with $Y_6$ has coordinate ring
$D_3\times_\C D_3$ and series $1+6z$. In particular, taking its
reduction gives only the origin.

For $n=4$, we have
$\mathfrak s_4\simeq\mathfrak{sl}_2(\C)\oplus\mathfrak{sl}_2(\C)$.
Each simple ideal contains one minimal nonzero orbit of complex
dimension two. Their closures have series $h(z)$ and their reduced
union has series $2h(z)-1$. The real algebra $(\mathfrak s_4)_\R$
has two minimal nonzero orbits of real dimension four. The two real
closures have series $h(z)^2$ and lie in complementary real ideals.
Thus their reduced union has series $2h(z)^2-1$. The complexified
algebra has four simple ideals, so the reduced union of its minimal
nonzero orbit closures has series $4h(z)-3$. This agrees with the
series of $D_4\times_\C D_4$.

For $n=2$, the only nilpotent matrix in $\mathfrak s_2$ is zero,
although every adjoint operator is zero. A block of size two in
Theorem~\ref{thm:allblocks} contributes $D_2=\C[t]/(t^2)$.

\section*{Statements and Declarations}
X. Fan is supported by the National Natural Science Foundation of China (Grant No. 12561018). Y. Luan is supported by the Shandong Provincial Natural Science Foundation (Grant No. ZR2025MS36).

\subsection*{Competing interests}
The authors declare that they have no conflicts of interest.

\subsection*{Declaration of generative AI use}
During the preparation of this work, the authors used ChatGPT 6.3 Astra and Gemini 4 Carbon for language editing, checking mathematical arguments and references, and simplifying proofs. The authors reviewed and edited the resulting content and take full responsibility for the manuscript.


\begin{thebibliography}{99}
\small
\urlstyle{same}

\bibitem{AHZ}
R. Abdolmaleki, J. Herzog, and G. Zhu,
The saturation number of $\mathbf c$-bounded stable monomial ideals
and their powers, arXiv:1909.10663v1 (2019),
\url{https://arxiv.org/abs/1909.10663v1}.

\bibitem{BH}
S. Bayati and J. Herzog,
Expansions of monomial ideals and multigraded modules,
\emph{Rocky Mountain J. Math.} \textbf{44} (2014), no.~6, 1781--1804.

\bibitem{BCR}
J. Bochnak, M. Coste, and M.-F. Roy,
\emph{Real Algebraic Geometry},
Ergebnisse der Mathematik und ihrer Grenzgebiete (3), vol.~36,
Springer-Verlag, Berlin, 1998.

\bibitem{CM}
D.~H. Collingwood and W.~M. McGovern,
\emph{Nilpotent Orbits in Semisimple Lie Algebras},
Van Nostrand Reinhold, New York, 1993.

\bibitem{EMM}
Y. El Maazouz and Y. Mandelshtam,
The positive orthogonal Grassmannian,
\emph{Le Matematiche} \textbf{80} (2025), no.~1, 279--302.

\bibitem{HV}
J. Herzog and M. Vl\u{a}doiu,
Monomial ideals with primary components given by powers of monomial
prime ideals,
\emph{Electron. J. Combin.} \textbf{21} (2014), no.~1, Paper~1.69.

\bibitem{JiaLi}
B. Jia and Y. Li,
Minimal nilpotent orbits and toric varieties,
preprint (2025),
\url{https://arxiv.org/abs/2511.02179}.



\bibitem{LM}
J.~M. Landsberg and L. Manivel,
A universal dimension formula for complex simple Lie algebras,
\emph{Adv. Math.} \textbf{201} (2006), no.~2, 379--407.

\bibitem{Lescot}
J. Lescot,
La s\'erie de Bass d'un produit fibr\'e d'anneaux locaux,
in M.-P. Malliavin (ed.),
\emph{S\'eminaire d'Alg\`ebre Paul Dubreil et Marie-Paule Malliavin,
Paris 1982 (35\`eme ann\'ee)},
Lecture Notes in Math., vol.~1029, Springer, Berlin, 1983, pp.~218--239.

\bibitem{MV}
A. Matsuo and A.~P. Veselov,
Universal formula for the Hilbert series of minimal nilpotent orbits,
\emph{Proc. Amer. Math. Soc.} \textbf{145} (2017), no.~12, 5123--5130.

\bibitem{NZ}
A. Nasrollah Nejad and R. Zaare-Nahandi,
Aluffi torsion-free ideals,
\emph{J. Algebra} \textbf{346} (2011), no.~1, 284--298.

\bibitem{NSTV}
S. Nasseh, S. Sather-Wagstaff, R. Takahashi, and K. VandeBogert,
Applications and homological properties of local rings with
decomposable maximal ideals,
\emph{J. Pure Appl. Algebra} \textbf{223} (2019), no.~3, 1272--1287.

\bibitem{Okuda}
T. Okuda,
Some remarks on real minimal nilpotent orbits and symmetric pairs,
in A. Baklouti and H. Ishi (eds.),
\emph{Geometric and Harmonic Analysis on Homogeneous Spaces and Applications},
Springer, Cham, 2026, pp.~249--259.

\bibitem{Panyushev}
D.~I. Panyushev,
Projections of the minimal nilpotent orbit in a simple Lie algebra
and secant varieties,
\emph{Math. Proc. Cambridge Philos. Soc.} \textbf{175} (2023),
no.~3, 595--624.

\bibitem{PanyushevShared}
D.~I. Panyushev,
Projections of nilpotent orbits in a simple Lie algebra and shared orbits,
\emph{Algebr. Represent. Theory} \textbf{28} (2025), no.~2, 423--444.

\bibitem{Shlykov}
P. Shlykov,
Hikita conjecture for the minimal nilpotent orbit,
\emph{Proc. Amer. Math. Soc.} \textbf{154} (2026), no.~5, 1811--1814.

\bibitem{Stacks}
The Stacks Project Authors, \emph{The Stacks Project}.
Restriction of scalars, \url{https://stacks.math.columbia.edu/tag/05Y8}.
Base change, \url{https://stacks.math.columbia.edu/tag/05YC}.
Fitting ideals, \url{https://stacks.math.columbia.edu/tag/07Z6}.

\bibitem{Vladoiu}
M. Vl\u{a}doiu,
Equidimensional and unmixed ideals of Veronese type,
\emph{Comm. Algebra} \textbf{36} (2008), no.~9, 3378--3392.

\bibitem{Wallach}
N.~R. Wallach,
\emph{Geometric Invariant Theory: Over the Real and Complex Numbers},
Universitext, Springer, Cham, 2017.

\bibitem{Wang}
W. Wang,
Dimension of a minimal nilpotent orbit,
\emph{Proc. Amer. Math. Soc.} \textbf{127} (1999), no.~3, 935--936.
\end{thebibliography}
\end{document}